\documentclass[11pt,sort&compress]{elsarticle}
\usepackage[T1]{fontenc}
\usepackage{lmodern}
\usepackage{amssymb,amsmath,mathtools,amsthm}
\usepackage[margin=25mm]{geometry}
\usepackage{tikz}
\usepackage{upquote}
\usetikzlibrary{shapes.geometric}
\usepackage{booktabs,microtype,xcolor}
\newif\ifshowchanges
\showchangestrue

\usepackage[colorlinks=true,allcolors=blue]{hyperref}
\hypersetup{pdftitle={On the determination of Hamming graphs by their distance spectra},
  pdfauthor={Sakander Hayat and Murad ul Islam Khan}}

\numberwithin{equation}{section}
\newtheorem{theorem}{Theorem}[section]
\newtheorem{lemma}[theorem]{Lemma}
\newtheorem{corollary}[theorem]{Corollary}
\newtheorem{proposition}[theorem]{Proposition}
\theoremstyle{definition}
\newtheorem{example}[theorem]{Example}

\newtheorem{problem}[theorem]{Problem}

\DeclareMathOperator{\diam}{diam}
\newcommand{\D}{\mathcal{D}}
\newcommand{\F}{\mathbb{F}}
\newcommand{\G}{\Gamma}
\newcommand{\M}{\Omega}

\newcommand{\one}{\mathbf{j}}

\newcommand{\DG}{\D_\G}
\newcommand{\DOm}{\D_\M}
\newcommand{\Z}{\mathbb{Z}}

\DeclareMathOperator{\rank}{rank}
\newcommand{\cart}{\mathbin{\square}}
\newcommand{\hamm}{\mathrm{h}}

\begin{document}
\begin{frontmatter}
\journal{European Journal of Combinatorics}

\setcounter{page}{1}
\title{On the determination of Hamming graphs by their distance spectra}

\cortext[x]{Corresponding author}
\author[1]{Sakander Hayat\corref{x}}
\ead{sakander1566@gmail.com}

\author[3]{Murad ul Islam Khan}
\ead{muradulislam@uoh.edu.pk}

\address[1]{\emph{Faculty of Science, \\
Universiti Brunei Darussalam, \\
Jln Tungku Link, Gadong BE1410, Brunei Darussalam\vspace*{0.2cm}}}

\address[3]{\emph{Department of Mathematics,\\
University of Haripur, Haripur 22620, Pakistan\vspace*{0.2cm}}}

\begin{abstract}
Over a decade ago, Koolen, Hayat and Iqbal asked whether the Hamming graph $H(d,q)$
is determined by its distance spectrum for $q\ne4$. In this paper,
we show that, for each even integer $q\geq6$ and each integer
$d\geq q(q-2)/2$, there exists a Cayley graph which is distance
cospectral with $H(d,q)$ but is not distance-regular. As a by-product, we give an affirmative 
answer to another problem posed by Koolen, Hayat and Iqbal.
For each fixed even $q\geq6$, we give a quadratic lower bound in $d$ on the
number of such graphs up to isomorphism. For even $q\geq4$
and $d\geq q^3(q-2)/8$, we obtain such a Cayley graph having the
same valency as $H(d,q)$. We also give a non-regular
graph distance cospectral with $H(d,4)$ for each $d\geq5$.
On the other hand, we show that, for all $d\geq1$ and $q\geq2$,
the Hamming graph $H(d,q)$ is determined by its distance spectrum
among the isometric subgraphs of Hamming graphs.
\end{abstract}

\end{frontmatter}

\section{Introduction}\label{sec1}

For undefined terms, see the next section. For integers $d\geq1$
and $q\geq2$, the \emph{Hamming graph} $H(d,q)$ has as vertices the
$d$-tuples with entries from $\{0,1,\ldots,q-1\}$, where two vertices
are adjacent if and only if they differ in precisely one coordinate.
The $d$-cube $Q_d$ is the graph $H(d,2)$. We put $H(0,q)=K_1$.
The distance between two vertices of $H(d,q)$ is the number of
coordinates in which they differ.\par\medskip

Koolen, Hayat and Iqbal~\cite[Theorem~5.4]{KHI} showed that the
$d$-cube $H(d,2)$ is determined by its distance spectrum. In the same paper,
they posed the following two problems~\cite[Problems~6.5 and~6.6]{KHI}.

\begin{problem}\cite[Problems~6.5]{KHI}
Does there exist a non-distance-regular graph with the same distance
spectrum as a distance-regular graph?
\end{problem}\par\smallskip
\begin{problem}\cite[Problems~6.6]{KHI}
Are the Hamming graphs $H(d,q)$ determined by their distance spectrum
if $q\ne4$?
\end{problem}\par\smallskip

The reason for excluding $q=4$ is the following: The Shrikhande graph
and $H(2,4)$ are non-isomorphic strongly regular graphs with the same
parameters. Replacing one or more factors $H(2,4)$ in a Cartesian
product for $H(d,4)$ by the Shrikhande graph gives the Doob graphs.
They have the same intersection numbers as $H(d,4)$ and are distance
cospectral with it, see~\cite{BCN,Aal}. Note that the Doob graphs
are distance-regular and hence do not answer the first problem.
For the corresponding question concerning the adjacency spectrum of
$H(d,q)$, see Bang, van Dam and Koolen~\cite{BDK}.\par\medskip

In this paper, we answer the first problem in the affirmative and
the second one in the negative. In fact, we obtain the following
result.

\begin{theorem}\label{thm:main}
Let $q\geq6$ be an even integer and let $d\geq q(q-2)/2$ be
an integer. Then, there exists a Cayley graph $\M$ which is distance
cospectral with $H(d,q)$ and has valency $d(q-1)-2$ and diameter
$d+(q-2)^2/2$. Moreover, $\M$ is not distance-regular.
\end{theorem}

For example, $H(12,6)$ has valency $60$ and diameter $12$, whereas
our graph has valency $58$ and diameter $20$. In the latter graph,
there are adjacent vertices with two common neighbours and also
adjacent vertices with eight common neighbours. In $H(12,6)$, any
two adjacent vertices have four common neighbours.\par\medskip

One may ask whether the valency of the graph $\M$ in
Theorem~\ref{thm:main} can be taken to be $d(q-1)$, the valency of
$H(d,q)$. The following result shows that this is indeed the case
if $d$ is sufficiently large. Here, we may also take $q=4$.

\begin{theorem}\label{thm:same}
Let $q\geq4$ be an even integer and let $d\geq q^3(q-2)/8$ be
an integer. Then, there exists a Cayley graph $\M$ which is distance
cospectral with $H(d,q)$ and has valency $d(q-1)$ and diameter
$d+q^2(q-2)^2/8$. Moreover, $\M$ is not distance-regular.
\end{theorem}

Both constructions give graphs attaining the upper bound on the
diameter in Proposition~\ref{prop:diam} when $d$ is the least
dimension specified in the respective theorem. By taking Cartesian
products, we obtain, for fixed even $q\geq6$, a quadratic lower bound
on the number of non-isomorphic Cayley graphs which are distance
cospectral with $H(d,q)$ but are not distance-regular, see
Corollary~\ref{cor:count}.\par\medskip

For $q=4$, we give a further construction. In contrast to
Theorems~\ref{thm:main} and~\ref{thm:same}, the graphs obtained
from this construction are not regular.

\begin{theorem}\label{thm:four}
Let $d\geq5$ be an integer. For each integer $i$ with
$1\leq i\leq\lfloor d/5\rfloor$, there exists a transmission-regular
graph distance cospectral with $H(d,4)$, having diameter $d+2i$
and precisely the valencies $3d-i,3d-i+1,\ldots,3d$.
\end{theorem}

A graph is called a \emph{partial Hamming graph} if it is isometrically
embeddable in a Cartesian product of complete graphs. Note that the factors
need not have the same order. We show that no graph as in the above
three theorems is a partial Hamming graph. More precisely, we have
the following result.

\begin{theorem}\label{thm:partial}
Let $d\geq1$ and $q\geq2$ be integers and let $\G$ be a partial
Hamming graph on $q^d$ vertices. If $\rank\DG\leq d(q-1)+1$, then
\[
 \delta_0\geq d(q-1)q^{d-1},
\]
where $\delta_0$ is the largest distance eigenvalue of $\G$.
Equality holds if and only if $\G$ is isomorphic to $H(d,q)$.
In particular, $H(d,q)$ is determined by its distance spectrum among
the partial Hamming graphs.
\end{theorem}

This paper is organised as follows. In Section~\ref{sec:prelim},
we give some preliminaries and consider the argument used for the
$d$-cube. In Section~\ref{sec:construction}, we give a construction
using isometric subgraphs of cubes. In Section~\ref{sec:even}, we
apply this construction to products of even cycles and edges, and
prove Theorems~\ref{thm:main} and~\ref{thm:same}. In
Sections~\ref{sec:four} and~\ref{sec:partial}, we prove
Theorems~\ref{thm:four} and~\ref{thm:partial}, respectively.
We finish the paper with some open problems.

\section{Preliminaries}\label{sec:prelim}

All the graphs considered in this paper are finite, simple and
undirected. Let $\G$ be a connected graph with vertex set $V(\G)$
and edge set $E(\G)$. Put $n=\#V(\G)$. We write $x\sim y$ if $x$
and $y$ are adjacent. For two vertices $x$ and $y$, we denote their
distance by $d_\G(x,y)$ and write $\G_i(x)$ for the set of vertices
at distance $i$ from $x$. Put $\G(x)=\G_1(x)$. We denote the diameter
of $\G$ by $\diam\G$.\par\medskip

A connected graph $\G$ is called \emph{distance-regular} if, for any
two vertices $x,y$ at distance $i$, the number
$\#(\G_j(x)\cap\G(y))$ depends only on $i$ and $j$. In particular,
a distance-regular graph is regular and the number
$a_1=\#(\G(x)\cap\G(y))$ is independent of the edge $xy$.
If $x$ and $y$ are at distance $i$ in $H(d,q)$, then $y$ has
$i$, $i(q-2)$ and $(d-i)(q-1)$ neighbours at distance $i-1$, $i$
and $i+1$ from $x$, respectively, where we omit the empty layers
at the two ends. Thus, $H(d,q)$ is distance-regular of valency
$d(q-1)$ and diameter $d$.\par\medskip

The \emph{distance matrix} of $\G$ is the $(n\times n)$-matrix
$\D=\D(\G)=\DG$ whose $(x,y)$-entry is $d_\G(x,y)$. Its
eigenvalues are called the \emph{distance eigenvalues} of $\G$.
We denote the distinct distance eigenvalues by
$\delta_0>\delta_1>\cdots>\delta_t$, with respective multiplicities
$m_0,m_1,\ldots,m_t$, and write the distance spectrum as
$\{\delta_0^{(m_0)},\delta_1^{(m_1)},\ldots,\delta_t^{(m_t)}\}$.
Two connected graphs $\G$ and $\M$ are \emph{distance cospectral}
if their distance spectra are the same. If, moreover, $\G$ and $\M$
are not isomorphic, then we call $\M$ a \emph{distance cospectral
mate} of $\G$.\par\medskip

We denote by $I$, $J$ and $\one$ the identity matrix, the all-ones
matrix and the all-ones vector, respectively. We use subscripts to
indicate their orders whenever necessary. The \emph{transmission}
of $x$ is $\tau_\G(x)=\sum_{y\in V(\G)}d_\G(x,y)$. We say that
$\G$ is \emph{transmission-regular} if $\tau_\G(x)$ is independent
of $x$, that is, if $\DG\one=\delta_0\one$. By the Perron--Frobenius
theorem, $\delta_0$ is simple and has a positive eigenvector $\alpha$,
which we call a Perron vector of $\DG$. Note that
\begin{equation}\label{eq:rayleigh}
 \frac{\one^\top\DG\one}{n}\leq\delta_0,
\end{equation}
with equality if and only if $\G$ is transmission-regular.

\subsection{The distance spectrum of a Cartesian product}

For two connected graphs $\G$ and $\Lambda$ of orders $n$ and $v$,
respectively, the distance in their Cartesian product $\G\cart\Lambda$
is the sum of the distances in the two factors. Hence,
\begin{equation}\label{eq:product}
 \D(\G\cart\Lambda)=\DG\otimes J_v+J_n\otimes\D_\Lambda.
\end{equation}
We will use the following consequence of the formula of
Indulal~\cite[Theorem~2.1]{Ind} for the distance spectrum of a
Cartesian product, see also~\cite[Section~3.1]{Aal}.

\begin{lemma}\label{lem:prod}
Let $\G$ and $\M$ be transmission-regular graphs which are distance
cospectral. If $\Lambda$ is a connected transmission-regular graph, then
$\G\cart\Lambda$ and $\M\cart\Lambda$ are transmission-regular and
distance cospectral.
\end{lemma}
\begin{proof}
Let $\rho$ and $\sigma$ be the row sums of $\DG$ and $\D_\Lambda$,
respectively. Choose orthogonal eigenbases of these matrices containing
$\one_n$ and $\one_v$, respectively. By~\eqref{eq:product},
$\one_n\otimes\one_v$ has eigenvalue $v\rho+n\sigma$.
If $\DG z=\theta z$ and $z\perp\one_n$, then $z\otimes\one_v$
has eigenvalue $v\theta$. Similarly, $\one_n\otimes w$ has eigenvalue
$n\eta$ if $\D_\Lambda w=\eta w$ and $w\perp\one_v$. The remaining
$(n-1)(v-1)$ basis vectors have eigenvalue zero. As $\rho$ is also
the row sum of $\DOm$, the result follows.
\end{proof}

\begin{lemma}\label{lem:ham}
Let $d\geq1$ and $q\geq2$ be integers. Put $n=q^d$,
$b=d(q-1)$ and $c=q^{d-1}$. Then, the distance spectrum of $H(d,q)$ is
\begin{equation}\label{eq:ham}
 \bigl\{(bc)^{(1)},\ 0^{(n-b-1)},\ (-c)^{(b)}\bigr\},
\end{equation}
where an eigenvalue of multiplicity zero is omitted.
\end{lemma}
\begin{proof}
As $H(d,q)$ is the Cartesian product of $d$ copies of $K_q$, this
follows from the proof of Lemma~\ref{lem:prod}, using
$\D(K_q)=J_q-I_q$.
\end{proof}

\subsection{A necessary condition and a bound on the diameter}

We first consider the argument of Koolen, Hayat and Iqbal for the
$d$-cube. For an edge $xy$ of a connected graph $\M$, put
\[
 E(x,y)=\{z\in V(\M)\mid d_\M(x,z)=d_\M(y,z)\}.
\]

\begin{proposition}\label{prop:edge}
Let $\M$ be a connected graph distance cospectral with $H(d,q)$,
where $d\geq2$ and $q\geq2$. Then, for every edge $xy$ of $\M$,
\[
 \#E(x,y)\leq(q-2)q^{d-1}.
\]
Equality holds for every edge if and only if $\M$ is transmission-regular.
\end{proposition}
\begin{proof}
Put $n=q^d$, $c=q^{d-1}$ and $\D=\DOm$. By Lemma~\ref{lem:ham},
$\D^2+c\D$ has rank one. Thus, as in~\cite[Section~4]{KHI}, see
also~\cite{KHIcorr}, we may choose a Perron vector $\alpha$ such that
\[
 \D^2+c\D=\alpha\alpha^\top.
\]
Let $x\sim y$. As $d_\M(x,z)-d_\M(y,z)$ is $0$, $1$ or $-1$, we have
\begin{equation}\label{eq:edge}
 \begin{aligned}
 n-\#E(x,y)
 &=\sum_{z\in V(\M)}\bigl(d_\M(x,z)-d_\M(y,z)\bigr)^2\\
 &=(\D^2)_{xx}+(\D^2)_{yy}-2(\D^2)_{xy}
 =2c+(\alpha_x-\alpha_y)^2.
 \end{aligned}
\end{equation}
This proves the inequality. As $\M$ is connected, equality holds
for every edge if and only if $\alpha$ is constant.
\end{proof}

For $q=2$, we have $2c=n$. Hence, $\#E(x,y)=0$ for every edge
$xy$. The parities of the distances from a fixed vertex give a
bipartition of $\M$. As $\DOm$ has rank $d+1$ and exactly one
positive eigenvalue, $\M$ is isometrically embeddable in $Q_d$,
by~\cite[Theorem~5.2]{KHI}. Both graphs have $2^d$ vertices, so they
are isomorphic. For $q>2$, even equality on every edge does not, in
general, imply that $\M$ is isomorphic to $H(d,q)$, as we will see
in the next two sections.\par\medskip

For a transmission-regular graph, the triangle inequality gives
the following bound. For the corresponding inequality for homogeneous
compact metric spaces, see Herman and Pakianathan~\cite{HP}.

\begin{proposition}\label{prop:diam}
Let $\M$ be a transmission-regular graph distance cospectral with
$H(d,q)$, where $d\geq1$ and $q\geq2$ are integers. Then,
\[
 \diam\M\leq\left\lfloor\frac{2d(q-1)}q\right\rfloor.
\]
If $q$ divides $2d$, then equality holds if and only if there are
vertices $x,y$ such that every vertex of $\M$ lies on a shortest
path from $x$ to $y$.
\end{proposition}
\begin{proof}
Let $x,y$ be vertices at distance $\diam\M$. By Lemma~\ref{lem:ham},
\[
 q^d\diam\M
 \leq\sum_{z\in V(\M)}\bigl(d_\M(x,z)+d_\M(z,y)\bigr)
 =2d(q-1)q^{d-1}.
\]
Equality in the above inequality holds precisely when each summand
is $d_\M(x,y)$. Conversely, if such a pair $x,y$ exists, then
$d_\M(x,y)=2d(q-1)/q$, which is an upper bound on the diameter.
\end{proof}

\section{A construction using isometric subgraphs of cubes}
\label{sec:construction}

Let $q=2m$, where $m\geq2$ is an integer. Partition a set of $q$
labels into two sets $B_0$ and $B_1$ of size $m$. Let $t$ be a
positive integer and let $\Delta$ be the subgraph of $Q_t$ induced
by a nonempty set $S$ of binary $t$-tuples. We assume that
\begin{enumerate}
\item[\textup{(i)}] $\Delta$ is an isometric subgraph of $Q_t$, that
is, $d_\Delta(s,s')=d_{Q_t}(s,s')$ for all $s,s'\in S$;
\item[\textup{(ii)}] for each $i\in\{1,\ldots,t\}$, precisely half
of the elements of $S$ have a zero in the $i$-th coordinate.
\end{enumerate}
For $s=(s_1,\ldots,s_t)\in S$, put
\[
 V_s=\bigl\{((a_1,\varepsilon_1),\ldots,(a_t,\varepsilon_t))\mid
 a_i\in B_{s_i},\ \varepsilon_i\in\{1,-1\},\ 1\leq i\leq t\bigr\}.
\]
We define a graph $\G=\G(S,q)$ on the disjoint union of the sets
$V_s$, $s\in S$. Two vertices are adjacent if and only if they agree
outside one coordinate and have different labels in that coordinate,
irrespective of their signs. Note that each $V_s$ contains $q^t$
vertices. Hence, the order of $\G$ is $N=(\#S)q^t$.\par\medskip

We will use \textup{(i)} to determine the distances in $\G$ and
\textup{(ii)} to determine its distance eigenvalues.

\begin{lemma}\label{lem:metric}
Let $x=((a_i,\varepsilon_i))_{i=1}^t\in V_s$ and
$y=((a'_i,\varepsilon'_i))_{i=1}^t\in V_{s'}$. Then, $\G$ is connected,
$\diam\G=2t$ and
\begin{equation}\label{eq:metric}
 d_\G(x,y)=\sum_{i=1}^t
 \bigl(1-\varepsilon_i\varepsilon'_i\delta_{a_i,a'_i}\bigr),
\end{equation}
where $\delta_{a,b}$ denotes the Kronecker delta.
\end{lemma}
\begin{proof}
Each edge changes precisely one coordinate. If $a_i\ne a'_i$, then
at least one change in coordinate $i$ is necessary. If $a_i=a'_i$
and $\varepsilon_i\ne\varepsilon'_i$, then at least two changes are
necessary. This gives the right hand side of~\eqref{eq:metric} as a
lower bound on the length of a walk from $x$ to $y$.\par\medskip

By~\textup{(i)}, a shortest path in $\Delta$ from $s$ to $s'$ changes
each coordinate in which $s$ and $s'$ differ precisely once and no
other coordinate. Starting at $x$, whenever this path changes
coordinate $i$, replace $(a_i,\varepsilon_i)$ by
$(a'_i,\varepsilon'_i)$. As the two labels belong to different parts
of the partition, this gives an edge of $\G$. We now have a vertex
of $V_{s'}$.\par\medskip

In each remaining coordinate in which the entries differ, both
labels belong to $B_{s'_i}$. If the labels are distinct, one change
suffices. If the labels are equal, then choose a label
$a\in B_{s'_i}\setminus\{a_i\}$ and use $(a,1)$ as an intermediate
entry. This is possible as $m\geq2$. Both changes take place in
$V_{s'}$. This proves~\eqref{eq:metric}. Finally, the distance is
at most $2t$, with equality when all the signs of $x$ are reversed.
\end{proof}

\begin{proposition}\label{prop:lift}
The graph $\G(S,q)$ is transmission-regular with transmission $tN$
and distance spectrum
\begin{equation}\label{eq:lift}
 \bigl\{(tN)^{(1)},\ 0^{(N-tq-1)},\ (-N/q)^{(tq)}\bigr\}.
\end{equation}
If $\Delta$ is regular of valency $k$, then $\G(S,q)$ is regular of
valency $t(q-2)+qk$. If, moreover, $0<k<t$, then $\G(S,q)$ is
not distance-regular.
\end{proposition}
\begin{proof}
Let $Z$ be the $(N\times tq)$-matrix with rows indexed by the
vertices $x=((a_i,\varepsilon_i))_{i=1}^t$ of $\G$ and columns
indexed by the pairs $(i,a)$, $1\leq i\leq t$, $a\in B_0\cup B_1$,
with
\[
 Z_{x,(i,a)}=\varepsilon_i\delta_{a_i,a}.
\]
By Lemma~\ref{lem:metric}, we have
\begin{equation}\label{eq:gram}
 \DG=tJ_N-ZZ^\top.
\end{equation}
Changing the sign in coordinate $i$ permutes the rows of $Z$,
negates the columns indexed by $(i,a)$ and leaves the remaining
columns unchanged. Hence, each column has sum zero and columns
belonging to different coordinates are orthogonal. Two distinct
columns belonging to the same coordinate have disjoint supports.
For $a\in B_h$, there are precisely $(\#S)/2$ elements $s$ of $S$
with $s_i=h$, by~\textup{(ii)}. Each such $V_s$ contains $2q^{t-1}$
vertices with label $a$ in coordinate $i$. Thus,
\[
 Z^\top\one=0,\qquad Z^\top Z=\frac Nq I_{tq}.
\]
It follows from~\eqref{eq:gram} that $\DG\one=tN\one$ and
$\DG Z=-(N/q)Z$. The orthogonal complement of the space spanned by
$\one$ and the columns of $Z$ is in the kernel of $\DG$. This
proves~\eqref{eq:lift}.\par\medskip

Now, let $x\in V_s$, and let $F_i(x)$ be the set of vertices
agreeing with $x$ outside coordinate $i$. Write $s^{(i)}$ for the
word obtained from $s$ by changing its $i$-th bit. Then,
\[
 \#F_i(x)=
 \begin{cases}
  2q,&\text{if }s^{(i)}\in S,\\
  q,&\text{if }s^{(i)}\notin S.
 \end{cases}
\]
In either case, $F_i(x)$ induces a complete graph with a perfect
matching removed, the non-adjacent pairs having the same label
and opposite signs in coordinate $i$. If $\Delta$ is regular of
valency $k$, then the valency of $x$ is
$k(2q-2)+(t-k)(q-2)=t(q-2)+qk$.\par\medskip

Let $y\in F_i(x)$ be adjacent to $x$. Any neighbour of $x$ outside
$F_i(x)$ differs from $y$ in two coordinates. Hence,
\begin{equation}\label{eq:common}
 \#(\G(x)\cap\G(y))=\#F_i(x)-4=
 \begin{cases}
  2q-4,&\text{if }s^{(i)}\in S,\\
  q-4,&\text{if }s^{(i)}\notin S.
 \end{cases}
\end{equation}
As $q\geq4$, each $F_i(x)$ contains a neighbour of $x$. Thus, for
$0<k<t$, both values in~\eqref{eq:common} occur at $x$ and there
is no constant $a_1$.
\end{proof}

\subsection{A regular group of automorphisms}

We recall that a group of permutations acts \emph{regularly} if,
for each ordered pair of points, there is precisely one element
taking the first point to the second. A graph admitting a regular
group of automorphisms is a Cayley graph. Indeed, identifying each
group element $g$ with the image $gx$ of a fixed vertex $x$, we
have $gx\sim hx$ if and only if $x\sim g^{-1}hx$.

\begin{lemma}\label{lem:cayley}
Suppose that a group $L$ of automorphisms of $Q_t$ acts regularly
on $S$. Suppose further that each $g\in L$ is obtained by permuting
the coordinates and then changing the bits in a set of coordinates
depending on $g$. Then, $\G(S,q)$ is a Cayley graph.
\end{lemma}
\begin{proof}
Identify $B_h$ with $\{h\}\times\Z_m$, and write a sign as $(-1)^e$,
where $e\in\Z_2$. Thus, a vertex of $\G$ can be written as $(s,z)$,
where $s\in S$ and $z\in A=(\Z_m\times\Z_2)^t$. The translations
\[
 (s,z)\longmapsto(s,z+a),\qquad a\in A,
\]
are automorphisms of $\G$ acting regularly on each $V_s$.
For $g\in L$, write $g(s)=\pi_g(s)+b_g$, where $\pi_g$ is a
permutation of the coordinates and $b_g\in\F_2^t$. The mapping
\[
 (s,z)\longmapsto\bigl(g(s),\pi_g(z)\bigr)
\]
also preserves adjacency. In fact, a change of a bit interchanges
the two sets of labels by the same bijection at every vertex.
These mappings form a group isomorphic to $L$ and normalise the
group of translations. Given $(s,z)$ and $(s',z')$, there is a unique
$g\in L$ with $g(s)=s'$ and then a unique $a=z'-\pi_g(z)$.
Hence, the group $A\rtimes L$ acts regularly on $V(\G)$.
\end{proof}

\begin{lemma}\label{lem:cycles}
Let $\ell_1,\ldots,\ell_u$ be integers at least two, and let
$v\geq0$ be an integer. Put $t=\ell_1+\cdots+\ell_u+v\geq1$. Then,
\[
 \Delta=C_{2\ell_1}\cart\cdots\cart C_{2\ell_u}\cart Q_v
\]
has an embedding in $Q_t$ satisfying \textup{(i)}, \textup{(ii)}
and the hypothesis of Lemma~\ref{lem:cayley}. Here, $Q_0=K_1$ and
an empty product of cycles is omitted.
\end{lemma}
\begin{proof}
For $\ell\geq2$, consider the following automorphism of $Q_\ell$:
\[
 (s_1,\ldots,s_\ell)\longmapsto(1-s_\ell,s_1,\ldots,s_{\ell-1}).
\]
Starting at the zero word and applying this automorphism successively,
we change the coordinates in the order
$1,2,\ldots,\ell,1,2,\ldots,\ell$ and return to the zero word.
On a shortest arc of this cycle, the coordinates changed are distinct.
Thus, the cycle is isometric. Denote the above automorphism by
$g$. As $g^\ell$ complements every bit, opposite vertices correspond
to complementary words and $g^{2\ell}=1$. The orbit of the zero word
has size $2\ell$. Hence, $\langle g\rangle$ has order $2\ell$ and
acts regularly on this orbit.\par\medskip

For $Q_v$, we use the translations of $\F_2^v$. Now, take the
Cartesian product of the above embeddings on disjoint sets of
coordinates. Distances add, each coordinate is still balanced and
the direct product of the indicated groups acts regularly on $S$.
\end{proof}

\section{Cayley graphs distance cospectral with
\texorpdfstring{$H(d,q)$}{H(d,q)}}\label{sec:even}

Let $q=2m$, where $m\geq2$. By Lemma~\ref{lem:ham} and
Proposition~\ref{prop:lift}, the graph $\G(S,q)$ is distance
cospectral with $H(d,q)$ if
\[
 tq=d(q-1),\qquad (\#S)q^t=q^d.
\]
As $q$ and $q-1$ are relatively prime, these conditions are equivalent
to
\begin{equation}\label{eq:match}
 d=qr,\qquad t=(q-1)r,\qquad \#S=q^r
\end{equation}
for some positive integer $r$. In this case, $\diam\G=2t$ and,
if $\Delta$ is regular of valency $k$, then the difference between
the valencies of $\G$ and $H(d,q)$ is
\begin{equation}\label{eq:difference}
 t(q-2)+qk-d(q-1)=qk-2t.
\end{equation}
We first give two choices for $\Delta$. The first gives a graph
of valency two less than that of $H(d,q)$. For $m\geq3$, the second
gives a graph of larger valency.

\subsection{Two choices for the graph \texorpdfstring{$\Delta$}{Delta}}

For a graph $X$, we denote by $X^{\cart h}$ the Cartesian product
of $h$ copies of $X$, where $X^{\cart 0}=K_1$. Put
\[
 r_2=m-1,\qquad r_3=(m-1)(m+2),\qquad
 h=m^2-m-2=(m-2)(m+1).
\]

\begin{proposition}\label{prop:two}
Let $q=2m$. For $a=2$ and $m\geq3$, or $a=3$ and $m\geq2$,
there exists a Cayley graph $\M_a$ which is distance cospectral
with $H(qr_a,q)$, has diameter $2(q-1)r_a$ and is not
distance-regular. Its valency is
\[
 \begin{cases}
  qr_2(q-1)-2,&\text{if }a=2,\\
  qr_3(q-1)+2h,&\text{if }a=3.
 \end{cases}
\]
\end{proposition}
\begin{proof}
Put $r=r_a$ and take
\begin{equation}\label{eq:base}
 \Delta_a=C_{2m^a}\cart Q_{a-1}\cart C_{2m}^{\cart(r-a)}.
\end{equation}
Note that $r\geq a$ in both cases. By Lemma~\ref{lem:cycles},
$\Delta_a$ is isometrically embeddable in $Q_t$, where
\[
 t=m^a+a-1+(r-a)m.
\]
As $(m-1)r=m^a-am+a-1$ for $a=2,3$, we obtain
\[
 t=(q-1)r,\qquad
 \#V(\Delta_a)=2m^a\,2^{a-1}(2m)^{r-a}=q^r.
\]
Let $S$ be the image of the vertex set of $\Delta_a$ under the
embedding of Lemma~\ref{lem:cycles}. By~\eqref{eq:match} and
Lemma~\ref{lem:cayley}, $\M_a=\G(S,q)$ is a Cayley graph distance
cospectral with $H(qr,q)$. Its diameter is $2t$, by
Lemma~\ref{lem:metric}.\par\medskip

The valency of $\Delta_a$ is $k=2+(a-1)+2(r-a)=2r-a+1$.
As $0<k<t$, Proposition~\ref{prop:lift} shows that $\M_a$ is
not distance-regular. By~\eqref{eq:difference}, the difference
between the two valencies is
\[
 qk-2t=2r-q(a-1)=
 \begin{cases}
  -2,&\text{if }a=2,\\
  2h,&\text{if }a=3.
 \end{cases}
\]
This proves the proposition.
\end{proof}

\begin{example}\label{ex:6}
Let $m=3$ and $a=2$. Then, $q=6$, $r=2$ and $t=10$. The graph
$\Delta_2$ is $C_{18}\cart K_2$ and has $36$ vertices. Put
$n=36\cdot6^{10}=6^{12}$. The common distance spectrum of $\M_2$
and $H(12,6)$ is
\[
 \bigl\{(10n)^{(1)},\ 0^{(n-61)},\ (-6^{11})^{(60)}\bigr\}.
\]
The valency and diameter of $\M_2$ are $58$ and $20$, respectively.
By~\eqref{eq:common}, the ends of an edge of $\M_2$ have either
two or eight common neighbours. On the other hand, by
Proposition~\ref{prop:edge}, for each edge $xy$ of either graph,
$\#E(x,y)=4\cdot6^{11}$.
\end{example}

\subsection{Proofs of Theorems~\ref{thm:main} and~\ref{thm:same}}

We use the following observation. If $xy$ is an edge of $X$ and
$z\in V(Y)$, then the common neighbours of $(x,z)$ and $(y,z)$ in
$X\cart Y$ are precisely the vertices $(w,z)$ with
$w\in X(x)\cap X(y)$. Thus, if the number of common neighbours
of two adjacent vertices is not constant in $X$, then $X\cart Y$
is not distance-regular. Also, the Cartesian product of two Cayley
graphs is a Cayley graph, as the direct product of the two regular
groups acts regularly. In particular, we may take one of the factors
to be $H(s,q)$, since the translations of $\Z_q^s$ act regularly
on this graph.\par\medskip

\begin{proof}[Proof of Theorem~\ref{thm:main}]
Put $d_2=qr_2=q(q-2)/2$ and let
\[
 \M=\M_2\cart H(d-d_2,q).
\]
By Proposition~\ref{prop:two} and Lemma~\ref{lem:prod}, $\M$ is
distance cospectral with $H(d_2,q)\cart H(d-d_2,q)$, which is
isomorphic to $H(d,q)$. Its valency is $d(q-1)-2$ and its
diameter is
\[
 2(q-1)r_2+d-d_2=d+(q-2)r_2=d+\frac{(q-2)^2}{2}.
\]
The result now follows from~\eqref{eq:common} and the above observation.
\end{proof}

\begin{proof}[Proof of Theorem~\ref{thm:same}]
First, let $m\geq3$. By Proposition~\ref{prop:two}, the excess
$2h$ in the valency of $\M_3$ is cancelled by taking $h$ copies
of $\M_2$. Accordingly, put
\[
 X=\M_3\cart\M_2^{\cart h}.
\]
For $m=2$, we have $h=0$ and we put $X=\M_3$. In either case,
\[
 r_3+hr_2=(m-1)(m+2+h)=m^2(m-1).
\]
Put $d_*=qm^2(m-1)=q^3(q-2)/8$. By Lemma~\ref{lem:prod}, $X$ is
distance cospectral with $H(d_*,q)$ and has valency $d_*(q-1)$.
Moreover, $\diam X=2(q-1)m^2(m-1)$.\par\medskip

Now, put $\M=X\cart H(d-d_*,q)$. Then, $\M$ is a Cayley graph
distance cospectral with $H(d,q)$, of valency $d(q-1)$ and diameter
\[
 d+(q-2)m^2(m-1)=d+\frac{q^2(q-2)^2}{8}.
\]
As the two values in~\eqref{eq:common} occur in the factor $\M_3$,
the graph $\M$ is not distance-regular.
\end{proof}

For $q=6$, we have $h=4$. Thus, the Cartesian product of one copy
of $\M_3$ and four copies of $\M_2$ is distance cospectral with
$H(108,6)$. Both graphs have valency $540$, whereas their diameters
are $180$ and $108$, respectively. For $q=4$, we obtain a Cayley
graph of valency $48$ and diameter $24$ which is distance cospectral
with $H(16,4)$.\par\medskip

We next count the graphs obtained by taking products. In the
following corollary, the factors $\M_2$ and $\M_3$ can be used
independently of one another.

\begin{corollary}\label{cor:count}
Let $q=2m\geq6$ be even, $d_2=q(m-1)$ and $d_3=q(m-1)(m+2)$.
For each positive integer $d$, the number of pairwise non-isomorphic
Cayley graphs which are distance cospectral with $H(d,q)$ but
are not distance-regular is at least
\begin{equation}\label{eq:count}
 \sum_{j=0}^{\lfloor d/d_3\rfloor}
 \left(1+\left\lfloor\frac{d-jd_3}{d_2}\right\rfloor\right)-1.
\end{equation}
In particular, for fixed even $q\geq6$, this lower bound is
$d^2/(2d_2d_3)+O(d)$.
\end{corollary}
\begin{proof}
Let $i,j$ be nonnegative integers, not both zero, such that
$id_2+jd_3\leq d$. Put
\[
 X_{i,j}=\M_2^{\cart i}\cart\M_3^{\cart j}
              \cart H(d-id_2-jd_3,q).
\]
As in the proof of Theorem~\ref{thm:same}, $X_{i,j}$ is a Cayley
graph which is distance cospectral with $H(d,q)$ but is not
distance-regular. Its valency and diameter are, respectively,
\begin{equation}\label{eq:two-parameters}
 d(q-1)-2i+2hj,\qquad d+(q-2)(ir_2+jr_3).
\end{equation}
As $r_3+hr_2=m^2(m-1)>0$, these two numbers determine $i$ and $j$.
Thus, distinct choices of $(i,j)$ give non-isomorphic graphs.
Counting the choices for each $j$ gives~\eqref{eq:count}. Replacing
each floor in the summand by its argument introduces a total error
of $O(d)$, and the last assertion follows by summing the arithmetic
progression.
\end{proof}

Taking $j=0$ gives at least $\lfloor 2d/(q(q-2))\rfloor$ mates with
distinct valencies, all smaller than $d(q-1)$. Taking $i=hj$ gives
at least $\lfloor d/d_*\rfloor$ mates of valency $d(q-1)$ with
distinct diameters, where $d_*=q^3(q-2)/8$. The latter assertion
also holds for $q=4$, by
taking powers of $\M_3$.\par\medskip

If $d=id_2+jd_3$ and $i+j>0$, then~\eqref{eq:two-parameters} gives
$\diam X_{i,j}=2d(q-1)/q$. In particular, the bound of
Proposition~\ref{prop:diam} is attained for every positive multiple of
$d_2$, and it is attained by a mate of the same valency for every
positive multiple of $d_*$. Thus, for fixed even $q\geq6$, the
difference between the diameters of two distance cospectral Cayley
graphs of the same valency can be arbitrarily large.

\section{Non-regular graphs distance cospectral with
\texorpdfstring{$H(d,4)$}{H(d,4)}}\label{sec:four}

In this section, we construct a graph on $1\,024$ vertices, of
diameter seven and with two distinct valencies, which is distance
cospectral with $H(5,4)$. We first give a criterion for the distance
spectrum of a graph on binary words. For two words $x,y$ of the
same length, denote their Hamming distance by $\hamm(x,y)$.

\begin{lemma}\label{lem:sign}
Let $d\geq1$, $n=4^d$ and $b=3d$. Let $\G$ be a connected graph
on a set of $n$ binary words of length $b$ such that
$d_\G(x,y)=\hamm(x,y)/2$ for all $x,y$. Let $Z$ be the
$(n\times b)$-matrix with $Z_{xi}=(-1)^{x_i}$. Then, $\G$ is
distance cospectral with $H(d,4)$ if and only if
\begin{equation}\label{eq:sign}
 Z^\top\one=0,\qquad Z^\top Z=nI_b.
\end{equation}
In this case, $\G$ is transmission-regular.
\end{lemma}
\begin{proof}
As the inner product of the rows indexed by $x$ and $y$ is
$b-2\hamm(x,y)$, we have
\[
 4\DG=bJ-ZZ^\top=BCB^\top,\qquad
 B=(\one\ \ Z),\qquad C=\operatorname{diag}(b,-1,\ldots,-1).
\]
If~\eqref{eq:sign} holds, then $B^\top B=nI_{b+1}$ and the result
follows from Lemma~\ref{lem:ham}.\par\medskip

Conversely, let $\G$ be distance cospectral with $H(d,4)$. By
Lemma~\ref{lem:ham}, the nonzero eigenvalues of $4\DG$ are $bn$
once and $-n$ with multiplicity $b$. These are precisely the
eigenvalues of $CB^\top B$, as $BCB^\top$ and $CB^\top B$ have
the same nonzero eigenvalues with multiplicities. Taking determinants,
we obtain $\det(B^\top B)=n^{b+1}$. Each diagonal entry of $B^\top B$
is $n$. Thus, we have equality in Hadamard's inequality, so the
columns of $B$ are mutually orthogonal. This proves~\eqref{eq:sign}.
\end{proof}

\subsection{A graph on \texorpdfstring{$1\,024$}{1024} vertices}

Partition $3d$ binary coordinates into $r$ pairs of nonempty blocks
$(A_i,B_i)$, $1\leq i\leq r$. Let $P$ be a nonempty subset of
$\F_2^r$. For each $p=(p_1,\ldots,p_r)\in P$, take all words $x$
satisfying
\begin{equation}\label{eq:parities}
 \sum_{j\in A_i}x_j=\sum_{j\in B_i}x_j=p_i
 \quad\text{in }\F_2,\qquad 1\leq i\leq r.
\end{equation}
We call $p$ the \emph{pattern} of $x$. Two of the words so obtained
are adjacent if and only if they differ in precisely two coordinates.
Denote the resulting graph by $Y$. For each pattern, there are
$2^{3d-2r}$ words.\par\medskip

An edge of $Y$ either changes two bits in one block or changes one
bit in each block of a pair. In the latter case, precisely one bit
of the pattern changes. Thus, if $Y$ is connected, then $P$ induces
a connected subgraph of $Q_r$.

\begin{lemma}\label{lem:half}
If $P$ induces an isometric subgraph of $Q_r$, then $Y$ is
connected and $d_Y(x,y)=\hamm(x,y)/2$ for all vertices $x,y$ of $Y$.
\end{lemma}
\begin{proof}
Let $x,y$ have patterns $p,p'$, respectively. Take a shortest
path from $p$ to $p'$ in the subgraph induced by $P$. Whenever
the path changes bit $i$, change a bit differing from $y$ in
each of $A_i$ and $B_i$. Such a bit exists in each block as its
present parity is different from the required parity. We are now
left with an even number of differences in each block. Remove
these differences two at a time within the same block. Each step
reduces the Hamming distance to $y$ by two, and no edge can reduce
it by more than two. The result follows.
\end{proof}

\begin{proposition}\label{prop:1024}
Let $d=5$, $r=4$ and take the following block sizes and patterns:
\begin{equation}\label{eq:blockdata}
\begin{array}{c|cccc}
 i&1&2&3&4\\ \hline
 \#A_i&2&1&2&1\\
 \#B_i&2&2&2&3
\end{array}
\qquad
\begin{aligned}
 P=\{&0000,1000,1100,1110,\\[-2pt]
     &1111,0111,0011,0001\}.
\end{aligned}
\end{equation}
Then, $Y$ is a transmission-regular graph on $1\,024$ vertices
with distance spectrum
\[
 \bigl\{3840^{(1)},\ 0^{(1008)},\ (-256)^{(15)}\bigr\}.
\]
It has diameter seven and $512$ vertices of each of the valencies
$14$ and $15$.
\end{proposition}
\begin{proof}
The patterns in the order given in~\eqref{eq:blockdata} give the
isometric $8$-cycle of Lemma~\ref{lem:cycles}. Each pattern gives
$2^7$ vertices. Hence, $Y$ has $2^{10}$ vertices and, by
Lemma~\ref{lem:half}, $d_Y(x,y)=\hamm(x,y)/2$.\par\medskip

We check~\eqref{eq:sign}. In a block of size at least two and of
prescribed parity, each bit takes each value equally often. For
a block of size at least three, the same holds for the four
possible values of any two distinct bits. In a block of size two,
the product of the two corresponding signs is $(-1)^{p_i}$,
whose sum over $P$ is zero. For two bits in distinct blocks, at
least one of which has size at least two, the sum of the products
of their signs is zero for each fixed pattern, since the choices
in the different blocks are independent. Finally, the two singleton
blocks give the bits $p_2$ and $p_4$. Each of the four possibilities
for $(p_2,p_4)$ occurs twice in $P$. This proves~\eqref{eq:sign}.
The assertion on the distance spectrum and transmission-regularity
now follows from Lemmas~\ref{lem:sign} and~\ref{lem:ham}.\par\medskip

Each vertex has
$\sum_{i=1}^4\bigl(\binom{\#A_i}{2}+\binom{\#B_i}{2}\bigr)=8$
neighbours with the same pattern. Changing bit $i$ of the pattern,
when allowed, gives $(\#A_i)(\#B_i)$ neighbours. These four products
are $4,2,4,3$, respectively. Of the two changes allowed at any
pattern, one contributes four neighbours and the other contributes
two or three, each of the latter possibilities occurring at four
patterns. This proves the assertion on the valencies.\par\medskip

All the words have even weight. Hence, the Hamming distance between
any two of them is at most $14$. The zero word and the word with a
one in every position except the position in $A_2$ have patterns
$0000$ and $0001$, respectively, and are at Hamming distance $14$.
Thus, $\diam Y=7$.
\end{proof}

\begin{proof}[Proof of Theorem~\ref{thm:four}]
Let $Y$ be as in Proposition~\ref{prop:1024}. By Lemma~\ref{lem:prod},
\[
 Y^{\cart i}\cart H(d-5i,4)
\]
is transmission-regular and distance cospectral with $H(d,4)$.
Its diameter is $7i+d-5i=d+2i$. Choosing a vertex of valency $14$
in precisely $j$ of the $i$ copies of $Y$, and a vertex of valency
$15$ in each of the remaining copies, gives valency
$14j+15(i-j)+3(d-5i)=3d-j$. This proves the theorem.
\end{proof}

\subsection{The least dimension for the construction}

We show that the number of coordinates in~\eqref{eq:blockdata}
cannot be reduced if we use the construction in~\eqref{eq:parities}.
The following result concerns only this construction.

\begin{proposition}\label{prop:small}
Let $1\leq d\leq4$. If a connected graph $Y$ obtained
from~\eqref{eq:parities} is distance cospectral with $H(d,4)$,
then $Y$ is isomorphic to $H(d,4)$.
\end{proposition}
\begin{proof}
As $(\#P)2^{3d-2r}=4^d$ and $1\leq\#P\leq 2^r$, we have
\[
 \#P=2^{2r-d},\qquad \lceil d/2\rceil\leq r\leq d.
\]
If $r=d$, then $P=V(Q_r)$. For $r<d$, the possibilities for
$(d,r,\#P)$ are
\[
 (2,1,1),\quad (3,2,2),\quad (4,2,1),\quad (4,3,4).
\]
In each case, $P$ induces an isometric subgraph of $Q_r$. Indeed,
it induces a connected subgraph, and only the last case needs
explanation. A connected induced subgraph of $Q_3$ on four vertices
is a square, a claw or a path. An induced path of length three
changes three distinct coordinates, as otherwise its ends would
be adjacent. The other two graphs are clearly isometric.\par\medskip

By Lemmas~\ref{lem:half} and~\ref{lem:sign}, the sign columns are
balanced and mutually orthogonal. Call a coordinate of $P$ balanced
if the two bits occur equally often in that coordinate. A balanced
coordinate requires at least three positions in the corresponding
pair of blocks, as two singleton blocks would give equal columns.
An unbalanced coordinate requires at least six positions. In fact,
a singleton block would give an unbalanced column, and a block of
size two would give two columns with nonzero inner product.\par\medskip

For a claw, all three coordinates are unbalanced, and for a path
of length three, two coordinates are unbalanced. Hence, these
two cases would require at least $18$ and $15$ positions, respectively,
whereas only $12$ are available. In all remaining cases, $P$ is a
subcube of dimension $f=2r-d$. Its $f$ free coordinates and its
$r-f$ fixed coordinates require at least
\[
 3f+6(r-f)=3d
\]
positions. Thus, each free coordinate has block sizes $1,2$ in
some order and each fixed coordinate has block sizes $3,3$. A free
coordinate gives one triple of even parity, and a fixed coordinate
gives two triples of prescribed parity. These $d$ triples can be
chosen independently. The four words of prescribed parity on three
positions are mutually at Hamming distance two. Hence, $Y$ is the
Cartesian product of $d$ copies of $K_4$.
\end{proof}

\section{A characterisation among partial Hamming graphs}
\label{sec:partial}

We now consider graphs which are isometrically embeddable in a
Cartesian product of complete graphs. For the canonical metric
representation of a graph and its relation to the average distance,
we refer the reader to Graham and Winkler~\cite{GW} and
Klav\v{z}ar~\cite{Klavzar}.\par\medskip

Let $\G$ be a partial Hamming graph on $n\geq2$ vertices. Take
an isometric embedding of $\G$ in
\[
 K_{q_1}\cart K_{q_2}\cart\cdots\cart K_{q_t}.
\]
By omitting unused symbols and constant coordinates, we may assume
that $q_i\geq2$ and that every symbol occurs in its corresponding
coordinate. Identify each vertex with its image under the embedding.
For $1\leq i\leq t$ and $1\leq a\leq q_i$, put
\[
 p_{ia}=\frac1n\#\{x\in V(\G)\mid x_i=a\},\qquad
 b=\sum_{i=1}^t(q_i-1),\qquad
 A=\frac1{n^2}\one^\top\DG\one.
\]
Thus, $A$ is the average of the distances over all ordered pairs
of vertices, including the pairs $(x,x)$.

\begin{lemma}\label{lem:rank}
With the above notation, we have
\[
 \rank\DG=b+1,\qquad
 A=\sum_{i=1}^t\sum_{a=1}^{q_i}p_{ia}(1-p_{ia}).
\]
\end{lemma}
\begin{proof}
For each $i$, let $U_i$ be a $(q_i\times(q_i-1))$-matrix whose
columns form an orthonormal basis of $\one_{q_i}^{\perp}$. Then,
$U_iU_i^\top=I_{q_i}-J_{q_i}/q_i$. Let $Z_i$ be the matrix whose
row indexed by $x\in V(\G)$ is row $x_i$ of $U_i$. Put
$Z=(Z_1\ \cdots\ Z_t)$ and $\beta=\sum_{i=1}^t(1-1/q_i)$. As
distances in $\G$ are Hamming distances, we obtain
\begin{equation}\label{eq:partial-gram}
 \DG=\beta J-ZZ^\top.
\end{equation}

We claim that the columns of $(\one\ \ Z)$ are linearly
independent. A linear relation amongst them has the form
\[
 a_0+\sum_{i=1}^t f_i(x_i)=0\qquad(x\in V(\G)),
\]
where each $f_i$ is a linear combination of the columns of $U_i$.
In particular, the sum of its entries is zero. If $x\sim y$,
then $x$ and $y$ differ in precisely one coordinate, say $i$.
Subtracting the corresponding relations gives $f_i(x_i)=f_i(y_i)$.
Hence, for each $i$, the function $x\mapsto f_i(x_i)$ is constant
on every edge and so on $V(\G)$, by connectedness. All symbols
occur, so each $f_i$ is constant and therefore zero. This proves
the claim. As $\beta>0$, the rank assertion follows
from~\eqref{eq:partial-gram}.\par\medskip

For a fixed $i$, the number of ordered pairs differing in coordinate
$i$ is $\sum_a np_{ia}(n-np_{ia})$. Summing over $i$ proves the
second assertion.
\end{proof}

The following inequality relates the order of a partial Hamming
graph to its average distance and the rank of its distance matrix.
All logarithms are natural.

\begin{proposition}\label{prop:entropy}
Let $\G$ be a partial Hamming graph on $n\geq2$ vertices and put
$b=\rank\DG-1$ and $A=\one^\top\DG\one/n^2$. Then,
\begin{equation}\label{eq:entropy}
 \log n\leq b f\left(\frac Ab\right),\qquad
 f(x)=\frac{-x\log x}{1-x}\quad(0<x<1).
\end{equation}
Equality holds if and only if $\G$ is a Hamming graph.
\end{proposition}
\begin{proof}
Take a vertex $X=(X_1,\ldots,X_t)$ of $\G$ uniformly at random.
As the embedding is injective, the entropy of $X$ is $\log n$.
By the subadditivity of entropy~\cite[Theorem~2.6.6]{CT}, we obtain
\begin{equation}\label{eq:subadd}
 \log n\leq-\sum_{i,a}p_{ia}\log p_{ia}
 =\sum_{i,a}(1-p_{ia})f(p_{ia}),
\end{equation}
with equality if and only if the $X_i$ are independent.\par\medskip

For $0<x<1$, we have
\[
 f'(x)=\frac{x-1-\log x}{(1-x)^2}>0,\qquad
 f''(x)=\frac{x-x^{-1}-2\log x}{(1-x)^3}<0.
\]
Indeed, the numerator of $f''(x)$ is zero at $x=1$ and its
derivative is $(1-x^{-1})^2$. Thus, $f$ is strictly increasing
and strictly concave. Observe that
\[
 \sum_{i,a}(1-p_{ia})=b,\qquad
 \sum_{i,a}(1-p_{ia})p_{ia}=A,
\]
by Lemma~\ref{lem:rank}. Applying Jensen's inequality
to~\eqref{eq:subadd}, with weights $(1-p_{ia})/b$, we obtain
\[
 \log n\leq\sum_{i,a}(1-p_{ia})f(p_{ia})
 \leq b f\left(\frac Ab\right).
\]
As $0<p_{ia}<1$, equality in the second inequality holds if and
only if all the $p_{ia}$ have the same value. In particular, all
the $q_i$ must then be equal, say to $q$. If we also have equality
in the first inequality, then each of the $q^t$ words occurs
with probability $q^{-t}$. Hence, $\G$ is isomorphic to $H(t,q)$.
Conversely, taking the usual embedding of $H(t,q)$, we have
equality in both inequalities.
\end{proof}

\begin{proof}[Proof of Theorem~\ref{thm:partial}]
Put $n=q^d$, $B=d(q-1)$ and $b=\rank\DG-1$. As $b\leq B$,
the strict concavity of $f$ and $f(0)=0$, by continuity, give
\[
 b f\left(\frac Ab\right)\leq B f\left(\frac AB\right),
\]
with equality if and only if $b=B$. Thus, by
Proposition~\ref{prop:entropy},
\[
 B f\left(\frac1q\right)=d\log q=\log n
 \leq b f\left(\frac Ab\right)
 \leq B f\left(\frac AB\right).
\]
As $f$ is strictly increasing, $A\geq B/q$. Now, by~\eqref{eq:rayleigh},
\[
 \delta_0\geq nA\geq d(q-1)q^{d-1}.
\]
If equality holds, then $b=B$, $A/b=1/q$, and we have equality
in~\eqref{eq:entropy}. By the proof of Proposition~\ref{prop:entropy},
each $p_{ia}$ is $1/q$ and the coordinates are independent. Thus,
the embedding has $d$ coordinates and $\G$ is isomorphic to $H(d,q)$.
The converse and the last assertion follow from Lemma~\ref{lem:ham}.
\end{proof}

\section{Open problems}\label{sec:open}

By Theorem~\ref{thm:main}, for each even integer $q\geq6$, there are
only finitely many positive integers $d$ for which $H(d,q)$ can be
determined by its distance spectrum. Our construction uses a
partition of the alphabet into two sets of equal size. Thus, the
following part of~\cite[Problem~6.6]{KHI} remains of interest.

\begin{problem}\label{prob:odd}
Let $q\geq3$ be odd. For which integers $d\geq2$ is $H(d,q)$
determined by its distance spectrum?
\end{problem}

Note that $H(2,3)$ is determined by its distance spectrum. Indeed,
by O~\cite[Theorem~1.1\textup{(c)}]{O}, the only connected graphs
with three distinct distance eigenvalues, the middle one zero and
the smallest one $-3$, are $H(2,3)$, the Petersen graph and its
complement. The last two graphs have ten vertices.\par\medskip

For $q\geq3$, let $d_{\min}(q)$ be the least dimension $d$ such
that $H(d,q)$ has a distance cospectral mate which is not
distance-regular, and put $d_{\min}(q)=\infty$ if no such $d$ exists.
By Theorems~\ref{thm:main} and~\ref{thm:four}, we have
\[
 d_{\min}(4)\leq5,\qquad
 d_{\min}(q)\leq q(q-2)/2\quad\text{for even }q\geq6.
\]

\begin{problem}\label{prob:minimum}
Determine $d_{\min}(q)$. In particular, is $d_{\min}(4)=5$?
\end{problem}

All the graphs constructed in this paper are transmission-regular,
including the non-regular graphs of Theorem~\ref{thm:four}.
By~\eqref{eq:edge}, the following question is equivalent to asking
whether $\#E(x,y)=(q-2)q^{d-1}$ for every edge $xy$ of every
connected graph distance cospectral with $H(d,q)$.

\begin{problem}\label{prob:transmission}
Is every connected graph distance cospectral with $H(d,q)$
transmission-regular?
\end{problem}

\begin{problem}\label{prob:diam}
Determine the transmission-regular graphs which are distance cospectral
with $H(d,q)$ and have diameter $\lfloor 2d(q-1)/q\rfloor$.
\end{problem}

\section*{Declarations}

\noindent\textbf{Competing interests}\\
The authors declare that they have no competing interests.\\[2mm]
\noindent\textbf{Data availability}\\
All constructions and proofs are given in the paper. No external
data were used.\\[2mm]
\noindent\textbf{Authors' contributions}\\
All authors contributed equally to this work.\\[2mm]
\noindent\textbf{Declaration of generative AI and AI-assisted
technologies in the manuscript preparation process}\\
During the preparation of this work, the authors used ChatGPT (OpenAI)
to assist in drafting and editing the manuscript, developing and checking
mathematical arguments, and writing and checking computational routines.
The authors take full responsibility for the content of the article.

\end{document}